\documentclass[11pt,a4paper,reqno]{amsart}
\usepackage[T1]{fontenc}
\usepackage[utf8]{inputenc}
\usepackage{lmodern}
\usepackage{amsmath,amssymb,mathtools}
\usepackage{enumitem}
\usepackage{microtype}
\usepackage[a4paper,margin=27mm]{geometry}
\usepackage{xcolor}
\usepackage[backend=biber,style=numeric,sorting=nyt,maxbibnames=99,
  doi=false,isbn=false,url=false,eprint=true]{biblatex}
\DeclareFieldFormat{labelnumberwidth}{#1\addperiod}
\AtEveryBibitem{\clearfield{eprintclass}}
\usepackage[colorlinks=true,allcolors=blue!50!black,pdfencoding=auto]{hyperref}
\usepackage{bookmark}
\allowdisplaybreaks[1]
\theoremstyle{plain}
\newtheorem{theorem}{Theorem}[section]
\newtheorem{lemma}[theorem]{Lemma}

\newtheorem{corollary}[theorem]{Corollary}

\numberwithin{equation}{section}
\newcommand{\tauedge}{\tau}
\DeclareMathOperator{\diam}{diam}
\title{Regular Bonnet-Myers sharp graphs are self-centered}
\author{Yanlong Ding}
\address{\textnormal{Yanlong Ding:}\endgraf\nobreak\indent School of Mathematical Sciences, University of Science and Technology of China, Hefei 230026, China.}
\email{dylustc@mail.ustc.edu.cn}

\author{Supanat Kamtue}
\address{\textnormal{Supanat Kamtue:}\endgraf\nobreak\indent Department of Mathematics and Computer Science, Faculty of Science Chulalongkorn University, Bangkok, Thailand}
\email{supanat.k@chula.ac.th}

\author{Shiping Liu}
\address{\textnormal{Shiping Liu:}\endgraf\nobreak\indent School of Mathematical Sciences, University of Science and Technology of China, Hefei 230026, China.}
\email{spliu@ustc.edu.cn}

\author{Chiyu Zhou}
\address{\textnormal{Chiyu Zhou:}\endgraf\nobreak\indent School of Mathematical Sciences, University of Science and Technology of China, Hefei 230026, China.}
\email{dovong@mail.ustc.edu.cn}
\date{December 9, 2026}
\begin{document}
\begin{abstract}
We prove that every finite connected regular Bonnet--Myers sharp simple graph is self-centered. Consequently, the classification of regular self-centered Bonnet--Myers sharp graphs due to Cushing, Kamtue, Koolen, Liu, M\"unch and Peyerimhoff (Adv. Math. 2020), applies without the self-centeredness assumption. 
Our proof is based on an analysis of the local geometry in the equality
case of M{\"u}nch and Wojciechowski's Laplacian comparison theorem.
\end{abstract}
\maketitle
\enlargethispage{4pt}
\section{Introduction}

On a locally finite graph, the Lin--Lu--Yau curvature $\kappa(x,y)$ of any edge $x\sim y$ \cite{LLY2011}, modified from Ollivier's Ricci curvature notion \cite{Ollivier}, is defined via comparing the optimal transportation distance between the two neighborhoods around $x,y$ with the combinatorial distance between them.  
For a locally finite connected graph with $\inf_{x\sim y}\kappa(x,y)>0$, it was shown in \cite{Ollivier, LLY2011} that the graph is finite, and 
\begin{equation}\label{eq:BM}
    \diam (G)\le\frac{2}{\inf_{x\sim y}\kappa(x,y)}.
\end{equation}
This is a discrete analogue of Bonnet-Myers theorem from Riemannian geometry. A graph is \emph{Bonnet--Myers sharp} if the equality in \eqref{eq:BM} holds. A vertex is a \emph{pole} if there exists a vertex $y\in V$ such that $d(x,y)=\diam(G)$.  A graph is \emph{self-centered} if every vertex is a pole. 

Cushing, Kamtue, Koolen, Liu, M\"unch, and Peyerimhoff classified regular self-centered Bonnet--Myers sharp graphs \cite[Theorem~1.6]{CKKLM2020}. Moreover, they showed that any $D$-regular Bonnet-Myers sharp graph $G$ has $\diam(G)\leq D$ \cite[Theorem~1.4]{CKKLM2020}. In the case that $\diam(G)=2$ or $D$, their classification do not need assume self-centeredess \cite[Theorems~9.1 and 9.6]{CKKLM2020}. Subsequently, Kamtue proved that regular Bonnet--Myers sharp graphs of diameter three are self-centered \cite[Theorem~1.2]{Kamtue2020}.
The question of removing self-centeredness in the general regular case was posed in \cite{CKKLM2020} and restated as
\cite[Conjecture~5.2]{CS2024}. Our main result answers this question.

\begin{theorem}\label{thm:main}
Let $G$ be a finite connected regular simple graph with at least two
vertices and diameter $L$. If its Lin--Lu--Yau curvature
satisfies $\kappa(x,y)\ge 2/L$ on every edge, then $G$ is self-centered.
\end{theorem}

Combining Theorem~\ref{thm:main} with
\cite[Theorem~1.6]{CKKLM2020} gives the following classification.

\begin{corollary}\label{cor:classification}
The finite connected regular Bonnet--Myers sharp simple graphs with at
least two vertices are precisely the Cartesian products
$G_1\square\cdots\square G_k$, $k\ge1$, whose factors have a common
degree-to-diameter ratio and belong to the following list:
\begin{enumerate}
\item the hypercubes $Q_a$, $a\ge1$;
\item the cocktail party graphs $CP(a)$, $a\ge3$;
\item the Johnson graphs $J(2a,a)$, $a\ge3$;
\item the halved cubes of even dimension $2a$, $a\ge3$;
\item the Gosset graph.
\end{enumerate}
\end{corollary}

Here $CP(a)$ is $K_{2a}$ with a perfect matching removed. The vertices
of $J(2a,a)$ are the $a$-element subsets of a
$2a$-element set, with adjacency when their intersection has size $a-1$.
The halved cube of even dimension $2a$ has the even-weight binary
vectors of length $2a$ as vertices, with adjacency at Hamming distance
two. For factors of degrees $D_i$ and diameters $L_i$, the product
condition means that
$D_i/L_i$ is independent of $i$.

The main step is local and does not require a diameter equality.
Throughout the proof, $G$ is a finite connected simple $D$-regular graph,
$D\ge1$, with graph distance $d$ and normalized Laplacian
\[
\Delta f(x)=\frac1D\sum_{y\sim x}\bigl(f(y)-f(x)\bigr).
\]
We write $B_j(x)$ and $S_j(x)$ for the ball and sphere of radius $j$. Under the assumption $\kappa\ge K>0$, the Laplacian comparison \cite[Theorem 4.1]{MW2019} gives the nonnegative functions
\[
h_x(v):=1-Kd_x(v)-\Delta d_x(v)\ge0,
\]
where \(d_x(v):=d(x,v)\).
We shall prove the following propagation statement.

\begin{theorem}[Local propagation]\label{thm:propagation-intro}
Let $m\ge0$ be an integer. If $h_r=0$ on $B_{m+1}(r)$, then
\[
h_s=0\,\,\text{on }B_m(r)\cup B_m(s)\,\,\text{for every }s\sim r.
\]
\end{theorem}
We prove this statement and the pairing property for vertices on the two
sides of the edge $rs$ in Theorem~\ref{thm:propagation}. The local transport
geometry used in the proof is related to Kamtue's analysis around a pole
\cite[Sections~5--6]{Kamtue2020}. We establish the needed statements
under equality only on a two-ball. Pairings associated with an edge
also occur in M\"unch's work on effective diameter and reflective graphs
\cite[Section~3]{Munch2022}. Our argument constructs the pairings from
local distance equalities, simultaneously with the propagation of those
equalities.

The induction has two stages. We first prove equality on the ball
centered at the neighboring vertex. Applying the lower-radius
statements with different centers then supplies one additional layer
of two-ball equalities. These rule out the remaining failure of
equality on the ball centered at the original vertex. For a
Bonnet--Myers sharp graph, the pairings immediately show that every
neighbor of a pole is itself a pole. Connectedness proves
Theorem~\ref{thm:main}.

\subsection*{Disclosure of AI assistance}
Generative artificial-intelligence tools were used to develop the
proofs, which build mainly on the methods of~\cite{Kamtue2020}, and to assist
with the exposition. The authors take responsibility for the
mathematical content and its verification.

\section{Settings}\label{sec:transport}
Let $G$ be a finite connected simple graph with graph
distance $d$. Its closed balls and spheres are given by
\[
B_j(x)=\{y\in V(G):d(x,y)\le j\},\qquad
S_j(x)=\{y\in V(G):d(x,y)=j\}.
\]

Let $\deg(x)=|S_1(x)|$ be the degree of vertex $x$ and define the normalized Laplacian by
\[
\Delta f(x)=\frac1 d_x\sum_{v\sim x}(f(v)-f(x)).
\]

For probability measures $\mu$ and $\nu$ on $V(G)$, let
$\Pi(\mu,\nu)$ denote the set of their couplings. The
$1$-Wasserstein distance is
\[
W_1(\mu,\nu)=\inf_{\pi\in\Pi(\mu,\nu)}
\sum_{x,y\in V(G)} d(x,y)\,\pi(x,y).
\]
For $0\le p\le1$, put $\mu_x^p=p\delta_x+(1-p)\sum_{z\sim x}\delta_z/\deg(x)$. The \emph{Lin--Lu--Yau curvature} \cite{LLY2011} of an edge $x\sim y$ is given by
\begin{equation*}
\kappa(x,y):=\lim_{p\uparrow1}\frac{\kappa_p(x,y)}{1-p}\,\,\text{with} \,\, \kappa_p(x,y):=1-W_1(\mu_x^p,\mu_y^p).
\end{equation*}
The quantity $\kappa_p(x,y)$ is \emph{Ollivier--Ricci curvature} for $x\sim y$ with idleness $p$. 
For $D-$regular graph, it was proved by Bourne et al. \cite{BCLMP2018} that 
\begin{equation}\label{eq:idle}
    \kappa(x,y)=\frac{D+1}{D}\kappa_{\frac{1}{D+1}}(x,y)=\frac{D+1}{D}\left(1-W_1(\mu_x^{\frac{1}{D+1}}, \mu_y^{\frac{1}{D+1}})\right).
\end{equation}
For the idleness $p=\frac{1}{D+1}$, the $1$-Wasserstein distance reduces to the following Monge problem:
\begin{equation}\label{eq:Monge}
   W_1(\mu_x^{\frac{1}{D+1}}, \mu_y^{\frac{1}{D+1}})=\min_{\substack{\phi:B_1(x)\to B_1(y)\\ \text{bijective}}}\sum_{v\in B_1(x)}\frac{d(v,\phi(v))}{D+1},
\end{equation}
where the transport map $\phi$ ranges over all bijections between $B_1(x)$ and $B_1(y)$, see, e.g., \cite[Example (The discrete case), p.~5]{Villani}. We call $\phi$ an \emph{optimal map} if it achieves the $\min$ in \eqref{eq:Monge}. Notice that there always exists an optimal map which fixes $B_1(x)\cap B_1(y)$ pointwise, see, e.g., \cite[Lemma 4.1]{BCLMP2018}. Following Kamtue \cite{Kamtue2020}, we call an optimal map \emph{good} if it fixes the intersection of the two balls. 

 For convenience, we write 
\[C(x,y):= (D+1)W_1(\mu_x^{\frac{1}{D+1}}, \mu_y^{\frac{1}{D+1}})=\min_{\substack{\phi:B_1(x)\to B_1(y)\\ \text{bijective}}}\sum_{v\in B_1(x)}d(v,\phi(v))\] for short. We combine \eqref{eq:idle} and \eqref{eq:Monge} into the following corollary. For related formulations, see, e.g., \cite[Proposition 2.7]{CKKLM2020}, \cite[Theorem~1.1]{Hehl2026}, \cite[Theorem 2.6]{MW2019}.
\begin{corollary}\label{cor:closed-ball-cost}
Let $G$ be a locally finite $D$-regular graph, and let $x\sim y$. Then
\begin{equation}\label{eq:cost}
\begin{aligned}
\kappa(x,y) &= \frac{D+1-C(x,y)}{D}.\\
\end{aligned}
\end{equation}
The minimum in $C(x,y)$ is
attained by a good optimal map.
\end{corollary}

The following Laplace comparison theorem due to M{\"u}nch and Wojciechowski~\cite{MW2019} plays an important role in our argument.
\begin{theorem}[Laplace comparison {\cite[Theorem 4.1]{MW2019}}]\label{thm:LaplaceComparison}
Let $G$ be a locally finite graph satisfying \(\min_{x\sim y}\kappa(x,y)\ge K\) for some $K\in \mathbb{R}$. Then for any vertices $x,v$
\begin{equation}\label{eq:LaplaceComparison}
    \Delta d_x(v)\leq 1-Kd_x(v).
\end{equation}
\end{theorem}
 In the remaining sections, we assume that
\[
\min_{x\sim y}\kappa(x,y)\ge K>0.
\]

\section{Local Geometry under Equality in Laplacian Comparison}\label{sec:local}

For any vertex $x$, we define the function $h_x$ as follows: \[h_x(v)=1-Kd_x(v)-\Delta d_x(v).\]
By Theorem \ref{thm:LaplaceComparison}, we see that $h_x\geq 0$.  

Unless otherwise stated, we assume throughout the remainder of this
paper that $G$ is $D$-regular, where $D\ge 1$. Write $\tauedge(x,y)=|S_1(x)\cap S_1(y)|$ and $t=DK-2$.
For adjacent $x,y$, since $|S_1(x)\cap S_1(y)|+|S_2(x)\cap S_1(y)|=D-1$, we have
\begin{equation}\label{eq:edge-defect}
Dh_x(y)=\tauedge(x,y)-t.
\end{equation}
In particular, $\tauedge(x,y)\ge t$ for every edge $x\sim y$, since
$h_x(y)\ge0$.

\begin{lemma}\label{lem:laplacian-radiality}
Let $o$ be a given vertex. Suppose that $x\sim y$ satisfying $d_o(y)=d_o(x)+1$ and
$h_o(x)=h_o(y)=0$. Then $\kappa(x,y)=K$, and every optimal map $\phi:B_1(x)\to B_1(y)$
satisfies
\begin{equation}\label{eq:radiality}
d_o(\phi(v))-d_o(v)=d\bigl(v,\phi(v)\bigr),\,\,\text{for any}\,\,v\in B_1(x).
\end{equation}
Moreover, if $x\in S_j(o)$ for $j\ge1$ and
$v\in S_j(o)\cap(B_1(y)\setminus B_1(x))$, then
$\phi^{-1}(v)$ is a common neighbor of $x,v$ in $S_{j-1}(o)$.
\end{lemma}

\begin{proof}

Since $d_o(y)=d_o(x)+1$ and $h_o(x)=h_o(y)=0$, we have $\Delta d_o(x)-\Delta d_o(y)=K$. Take any optimal map $\phi:B_1(x)\to B_1(y)$.
By definition, we have
\[
\begin{aligned}
\sum_{v\in B_1(x)}\bigl(d_o(\phi(v))-d_o(v)\bigr)
&=\sum_{v\in B_1(y)}d_o(v)-\sum_{v\in B_1(x)}d_o(v)\\
&=D+1+D\bigl(\Delta d_o(y)-\Delta d_o(x)\bigr)\\
&=D+1-DK.
\end{aligned}
\]
On the other hand, we derive by triangle inequality that 
\[\sum_{v\in B_1(x)}\bigl(d_o(\phi(v))-d_o(v)\bigr)\leq C(x,y)=D+1-D\kappa(x,y),\]
where the last equality follows from \eqref{eq:cost}. 
Combining the above two calculations yields $\kappa(x,y)\leq K$. This tells $\kappa(x,y)=K$ which forces the equality in the above estimate.

Since $d_o$ is
$1$-Lipschitz, the terms $d(v,\phi(v))-d_o(\phi(v))+d_o(v)$ are
nonnegative and sum to zero, proving \eqref{eq:radiality}.

Finally, for $v$ as in the last assertion, put $b=\phi^{-1}(v)$.
We have $b\in B_1(x)$, so $d_o(b)\ge j-1$, and $v\notin B_1(x)$,
so $b\ne v$. By \eqref{eq:radiality},
\[
0<d(b,v)=j-d_o(b)\le1.
\]
Thus $b\sim v$ and $d_o(b)=j-1$. In particular, $b\ne x$, so
$b\in B_1(x)$ also gives $b\sim x$.
\end{proof}

\begin{corollary}\label{cor:unit-moves}
Let $x\sim y$ and suppose $h_x(y)=0$.
Then every good optimal map
$\phi:B_1(x)\to B_1(y)$ satisfies that $v\sim\phi(v)$ for $v\in B_1(x)$
whenever $\phi(v)\neq v$.
\end{corollary}

\begin{proof}
Since $\Delta d_x(x)=1$, we have $h_x(x)=0$. Together with $h_x(y)=0$
and $d_x(y)=d_x(x)+1$, this allows us to apply
Lemma~\ref{lem:laplacian-radiality} with $o=x$. If $\phi(v)\neq v$,
then $v\in B_1(x)\setminus B_1(y)$ and $\phi(v)\in B_1(y)\setminus B_1(x)$,
because $\phi$ fixes the intersection of the two balls. Thus $d_x(v)=1$
and $d_x(\phi(v))=2$. Equation~\eqref{eq:radiality} then gives
$d(v,\phi(v))=2-1=1$.
\end{proof}

For two vertices $x,y\in V$, we call a bijection $\phi: B_1(x)\to B_1(y)$ is \emph{radial} associated with $o\in V$ if 
\begin{equation*}
d_o(\phi(v))-d_o(v)=d\bigl(v,\phi(v)\bigr)\qquad(v\in B_1(x)).
\end{equation*}

The next two lemmas extend the local geometry around a pole studied in \cite[Theorem 5.7]{CKKLM2020} and 
\cite[Lemmas~5.1--5.5 and Theorem~6.1]{Kamtue2020} to centers $c$
with $h_c=0$ on $B_2(c)$. Write
\begin{equation*}
    [x,y]=\{z:d(x,z)+d(z,y)=d(x,y)\}.
\end{equation*}

\begin{lemma}\label{lem:local}
Suppose $h_c=0$ on $B_2(c)$.
\begin{enumerate}[label=(\roman*),leftmargin=*]
\item\label{local:cp} For every $y\in S_2(c)$, the interval $[c,y]$
induces a cocktail party graph. In particular, each predecessor
$a\in S_1(c)\cap S_1(y)$ has a unique distinct nonadjacent predecessor,
called its \emph{opposite}. Any two distinct nonadjacent neighbors
of $c$ have a unique common neighbor in $S_2(c)$.
\item\label{local:xor} Every neighbor of $y$ in $S_2(c)$ is adjacent
to exactly one member of each opposite pair of predecessors of $y$.
\item\label{local:inside} A vertex in $S_1(c)$ adjacent to both members
of an opposite pair of predecessors of $y$ is adjacent to $y$.
\item\label{local:regularity} The induced subgraph $G[S_1(c)]$ is $t$-regular.
\end{enumerate}
\end{lemma}

\begin{proof}
Write $S_i=S_i(c)$. Fix $a\in S_1$ and choose a good optimal map
$\phi:B_1(c)\to B_1(a)$. Since $h_c(c)=h_c(a)=0$,
Lemma~\ref{lem:laplacian-radiality} with $o=c$ shows that $\phi$ is radial
with respect to $d_c$.

For $y\in S_2\cap S_1(a)$, put $b=\phi^{-1}(y)$. Radiality gives $d(b,y)=d_c(y)-d_c(b)=1$.
Since $\phi(c)=c$, we have $b\in S_1$. Also $b\notin B_1(a)$ because $\phi$ fixes $B_1(c)\cap B_1(a)$.
Choose a good optimal map $\psi:B_1(a)\to B_1(y)$. By the last assertion
of Lemma~\ref{lem:laplacian-radiality} with $o=c$, every predecessor of
$y$ outside $B_1(a)$ has preimage $c$ under $\psi$. Thus $b$ is the unique
opposite of $a$ in $[c,y]$, proving the cocktail party assertion.

Now let $b\in S_1$ be distinct from and nonadjacent to $a$. Since
$b\notin B_1(a)$, radiality gives $d_c(\phi(b))=2$ and $d(b,\phi(b))=1$.
Thus $\phi(b)$ is a common neighbor of $a,b$ in $S_2$. Any such common
neighbor has preimage $b$ under $\phi$ by the uniqueness of the opposite,
which proves \ref{local:cp}.

Fix opposite predecessors $a,b$ of $y$. Put $p=|S_1(y)\cap S_1|$,
$Q=S_1(y)\cap S_2$, and $Q_i=Q\cap S_1(i)$ for $i=a,b$. The equation
$h_c(y)=0$ gives $2p+|Q|=2DK$. The cocktail party structure and
\eqref{eq:edge-defect} give
\[
\tauedge(i,y)=p-2+|Q_i|\ge t,\qquad i=a,b.
\]
Thus both $Q_a$ and $Q_b$ have size at least $DK-p=|Q|/2$.
They are disjoint by \ref{local:cp}, so they partition $Q$ and both
triangle counts equal $t$. This proves \ref{local:xor} and the
triangle count on edges from $S_1$ to $S_2$. Edges from $c$ to $S_1$
also have $t$ triangles by \eqref{eq:edge-defect}, so every vertex of
$G[S_1]$ has degree $t$. This proves \ref{local:regularity}.

For an edge $a\sim u$ in $S_1$, put $n=|S_1(a)\cap S_1(u)\cap S_1|$.
Sending each common neighbor $y\in S_2$ of $a,u$ to the opposite
of $a$ in $[c,y]$ gives an injection into
$R=(S_1(u)\cap S_1)\setminus B_1(a)$. Indeed, the opposite is adjacent
to $u$ by the cocktail party structure, and determines $y$ by
\ref{local:cp}. Therefore
\[
t\le\tauedge(a,u)=1+n+|S_1(a)\cap S_1(u)\cap S_2|
\le1+n+|R|=t.
\]
Both inequalities are equalities, so the injection is onto.
If $a,b$ are opposite predecessors of $y$ and $u\in S_1$ is adjacent
to both, then $b\in R$.
Since the injection is onto, there is a vertex
$z\in S_1(a)\cap S_1(u)\cap S_2$ that maps to $b$. By the definition of
the injection, $b$ is the opposite of $a$ in $[c,z]$, so $z$ is a
common neighbor of $a,b$ in $S_2$. The vertex $y$ is also such a common
neighbor, so \ref{local:cp} gives $z=y$. Hence $y\sim u$, proving
\ref{local:inside}.
\end{proof}

\begin{lemma}\label{lem:distance-three}
Suppose $h_c=0$ on $B_2(c)$. Let $x,b\in S_1(c)$ be distinct and
nonadjacent, with common neighbor $v\in S_2(c)$. If
$y\in S_2(c)\cap S_1(x)$ and $v\notin B_1(y)$, then $d(b,y)=3$.
\end{lemma}

\begin{proof}
Let $x'$ be the opposite of $x$ in $[c,y]$.
The uniqueness in Lemma~\ref{lem:local}\ref{local:cp} gives
$b\not\sim y$, so $b\ne x'$. For adjacent $a_0,a_1\in B_2(c)$ with
$d_c(a_1)=d_c(a_0)+1$, the proof of Lemma~\ref{lem:local} gives
$\tauedge(a_0,a_1)=t$. Corollary~\ref{cor:unit-moves} then implies that
every nonfixed move of a good map from $B_1(a_0)$ to $B_1(a_1)$ has length one.
If $a\in S_1(c)$ is a common neighbor of $b,y$, choose a good optimal map
$\phi:B_1(a)\to B_1(y)$. By Lemma~\ref{lem:laplacian-radiality} with
$o=c$, the map $\phi$ is radial with respect to $d_c$.
Since $b\notin B_1(y)$, we have $d(b,\phi(b))=1$, and $\phi(b)$ lies
outside $B_1(a)$ because $\phi$ fixes the intersection of the two balls.
Radiality gives $d_c(\phi(b))=d_c(b)+1=2$, so
$\phi(b)\in (S_2(c)\cap S_1(b)\cap S_1(y))\setminus B_1(a)$.
We must have $a\neq x'$. Otherwise, since
$\phi(b)\notin B_1(x')$,
Lemma~\ref{lem:local}\ref{local:xor} implies that
$\phi(b)\sim x$, and hence $\phi(b)=v$,
contradicting $v\notin B_1(y)$.
This shows  $b\not\sim x'$.

If $b,y$ have a common neighbor, it lies in $S_1(c)$ or $S_2(c)$, so by
the preceding observation they have one, say $z$, in $S_2(c)$.
The vertex $z$ cannot be adjacent to $x$, as then $z=v$.
Consequently $z\sim x'$ by Lemma~\ref{lem:local}\ref{local:xor}.
Choose a good optimal map $\psi:B_1(x)\to B_1(y)$. Since $z\notin B_1(x)$, the preimage $b'=\psi^{-1}(z)$
satisfies $z\neq b'$.
As $\tauedge(x,y)=t$, Corollary~\ref{cor:unit-moves} gives $d(b',z)=1$.
By Lemma~\ref{lem:laplacian-radiality} with $o=c$,
we have $d_c(b')=d_c(z)-1=1$.
Moreover, $b'\in B_1(x)$ and $b'\neq x$,
since $\psi(x)=x$.
Thus $b'\in S_1(c)\cap S_1(x)\cap S_1(z)$.  Since $\psi$ fixes
the intersection of the two balls, $b'\not\sim y$.
Since $b'\sim x$, it is distinct from $x'$. By
Lemma~\ref{lem:local}\ref{local:inside}, $b'$ is nonadjacent
to $x'$. Thus both $b$ and $b'$ are opposite to $x'$ in $[c,z]$,
forcing $b=b'$, contrary to $b\not\sim x$ and $b'\sim x$.
The path $b-c-x-y$ now gives $d(b,y)=3$.
\end{proof}

\section{Propagation across an edge}\label{sec:induction}

For an edge $op$, partition $V$ into
\[
U=\{d_o<d_p\},\qquad W=\{d_p<d_o\},\qquad Z=\{d_o=d_p\},
\]
and write $A_i=A\cap S_i(o)$ and $n_A(v)=|S_1(v)\cap A|$ for
$A\in\{U,W,Z\}$. The function $d_p-d_o$ equals $1,-1,0$ on
$U,W,Z$, respectively. 
Assume $x\in U_i$ and $y\in W$ with $x\sim y$. Since $|d_o(x)-d_p(x)|\leq 1$, this implies $y\in W_{i+1}$.
Applying $\Delta+K$
to $d_p-d_o$ gives
\begin{equation}\label{eq:edge-defects}
D(h_p-h_o)(v)=
\begin{cases}
2n_W(v)+n_Z(v)-DK,& v\in U,\\
DK-2n_U(v)-n_Z(v),& v\in W,\\
n_W(v)-n_U(v),& v\in Z.
\end{cases}
\end{equation}

\begin{theorem}\label{thm:propagation}
Let $m\ge0$ be an integer, suppose $h_o=0$ on $B_{m+1}(o)$, and fix $p\sim o$.
\begin{enumerate}[label=(\roman*),leftmargin=*,beginpenalty=10000]
\item We have $h_p=0$ on $B_m(o)\cup B_m(p)$.
\item For $0\le i\le m$, the edges between $U_i$ and $W_{i+1}$ form a
perfect matching.
\item For each matched pair $u\in U_i$ and $w\in W_{i+1}$, we have
$S_1(u)\cap W=\{w\}$ and $S_1(w)\cap U=\{u\}$. Both vertices have exactly
$t$ neighbors in $Z$.
\item Exchanging the partners and fixing $Z$ defines an automorphism of
the induced subgraph
$G[Z\cup\bigcup_{i=0}^{m}(U_i\cup W_{i+1})]$.
\end{enumerate}
\end{theorem}

\begin{proof}
We prove the four assertions simultaneously by induction on $m$.
For $m=0$, equation~\eqref{eq:edge-defect}
gives $h_p(o)=h_o(p)=0$ and $\tauedge(o,p)=t$.
Also $h_p(p)=0$. The only pair is $o,p$, and their $Z$-neighbors
are exactly their common neighbors. This proves the base case.

\medskip
\noindent\emph{Consequences of the induction hypothesis.}
Let $m\ge1$. The case $m-1$ gives $h_p=0$ on
$B_{m-1}(o)\cup B_{m-1}(p)$ and the pairings
$\sigma:U_i\to W_{i+1}$ for $i<m$. For any such pair
$b,b'=\sigma(b)$, the common neighbors are exactly their shared
$t$ neighbors in $Z$. A good map $\phi:B_1(b)\to B_1(b')$ fixes the
intersection of the two balls, so it maps the remaining vertices
$S_1(b)\cap U$ bijectively onto $S_1(b')\cap W$. By Corollary~\ref{cor:unit-moves},
$v\sim\phi(v)$ for every $v\in S_1(b)\cap U$. Since this edge joins $U$ to
$W$, we have $d_o(\phi(v))=d_o(v)+1$. Thus $v\in U_m$ if and only if
$\phi(v)\in W_{m+1}$, and for $b\in U_{m-1}$ the map restricts to a bijection
\begin{equation}\label{eq:matched-neighbors}
S_1(b)\cap U_m\longrightarrow S_1(b')\cap W_{m+1}.
\end{equation}

For $c\in S_i(o)$, $1\le i\le m-1$, applying the induction hypothesis
successively along a geodesic from $o$ gives
$h_c=0$ on $B_{m-i}(c)$. Including the hypothesis at $o$,
we obtain
\begin{equation}\label{eq:inner-equalities}
\begin{aligned}
h_c&=0\quad\text{on } B_2(c) && (c\in B_{m-2}(o),\ m\ge2),\\
\tauedge(c,v)&=t && (c\in B_{m-1}(o),\ v\sim c),
\end{aligned}
\end{equation}
where the second line follows from \eqref{eq:edge-defect}.

\medskip
\noindent\emph{Common predecessors.}
For $1\le j\le m$, distinct $x,y\in S_j(o)$ have a common
neighbor in $S_{j-1}(o)$ if they are adjacent or if they share a
neighbor in $S_{j+1}(o)$.

If $x\not\sim y$ and $z\in S_{j+1}(o)$ is a common neighbor, then
$y\in S_j(o)\cap(B_1(z)\setminus B_1(x))$. Since $x,z\in B_{m+1}(o)$,
we have $h_o(x)=h_o(z)=0$. By the last assertion of
Lemma~\ref{lem:laplacian-radiality}, the preimage of $y$ under an optimal
map from $B_1(x)$ to $B_1(z)$ is a common neighbor of $x,y$ in $S_{j-1}(o)$.

For adjacent $x,y$, we induct on $j$. When $j=1$, the common predecessor
is $o$. For $j\ge2$, choose $x_0\in S_{j-1}(o)\cap S_1(x)$. If $x_0\sim y$,
then $x_0$ is a common predecessor. Otherwise choose a good optimal map
$\psi:B_1(x_0)\to B_1(x)$ and put $y_0=\psi^{-1}(y)$. Since
$h_o(x_0)=h_o(x)=0$, Lemma~\ref{lem:laplacian-radiality} shows that
$\psi$ is radial with respect to $d_o$. By \eqref{eq:inner-equalities}
and Corollary~\ref{cor:unit-moves}, every nonfixed move has length one.
Since $y\notin B_1(x_0)$, we have $d(y_0,y)=1$, and radiality gives
$d_o(y_0)=d_o(y)-1=j-1$. Also $y_0\in B_1(x_0)$ and $y_0\ne x_0$,
since $\psi(x_0)=x_0$. Thus $x_0\sim y_0$.

By induction on $j$, $x_0$ and $y_0$ have a common predecessor
$c\in S_{j-2}(o)$. The paths $c-x_0-x$ and $c-y_0-y$ give
$d(c,x),d(c,y)\le2$. Since $d(c,x)\geq d_o(x)-d_o(c)\geq 2$ and $d(c,y)\geq d_o(y)-d_o(c)\geq 2$, $x,y\in S_2(c)$. Since $c\in B_{m-2}(o)$,
\eqref{eq:inner-equalities} gives $h_c=0$ on $B_2(c)$.
Let $a$ be the opposite of $x_0$ in $[c,x]$.
By Lemma~\ref{lem:local}\ref{local:xor}, $y$ is adjacent to exactly one
of $x_0,a$. Since $y\not\sim x_0$, we have $y\sim a$. Also $a\sim c$
and $a\sim x$, so $d_o(x)-1\le d_o(a)\le d_o(c)+1$, and hence
$d_o(a)=j-1$. Therefore $a$ is a common predecessor of $x,y$.

\medskip
\noindent\emph{The next matching.}
For each $w\in W_{m+1}$, choose $b'\in W_m\cap[p,w]$.
For $b=\sigma^{-1}(b')$, \eqref{eq:matched-neighbors} gives a
neighbor of $w$ in $U_m$. To see uniqueness, fix a good radial map from
$B_1(b')$ to $B_1(w)$. Every $U_m$-neighbor $u$ of $w$ lies outside
$B_1(b')$ since $d_p(u)-d_p(b')=2$. Lemma~\ref{lem:laplacian-radiality}
gives a preimage of $u$ in $S_{m-1}(o)$
adjacent to $b'$ and $u$. 
This preimage lies at distance $m$ from $p$, so it lies in $U_{m-1}$. The induction gives  $b=\sigma^{-1}(b')$. The map is injective, proving
uniqueness. Denote this unique neighbor by $\pi(w)$.

For $b\in U_{m-1}$ and $b'=\sigma(b)$, denote the bijection in
\eqref{eq:matched-neighbors} by $\phi_b$. Each $u\in S_1(b)\cap U_m$ is
adjacent to $\phi_b(u)$, so $\pi(\phi_b(u))=u$ by the definition of $\pi$.
Since $\phi_b$ is onto $S_1(b')\cap W_{m+1}$, the restriction
\begin{equation}\label{eq:pi-restriction}
\pi:S_1(b')\cap W_{m+1}\longrightarrow S_1(b)\cap U_m
\end{equation}
is the inverse of $\phi_b$.

For every $u\in U_m$, the set $U_{m-1}\cap[o,u]$ is nonempty.
For each fixed $b$ in this set, \eqref{eq:pi-restriction} gives
exactly one $w\in W_{m+1}\cap S_1(b')$ with $\pi(w)=u$. Every
$w\in\pi^{-1}(u)$ arises in this way by choosing $b'\in W_m\cap[p,w]$.
It suffices to show that any two
distinct predecessors $b,c$ of $u$ determine the same $w$.
Write $b'=\sigma(b)$ and $c'=\sigma(c)$.

If $b\sim c$, then $b'\sim c'$ by the automorphism from the induction
hypothesis. Set
\[
A=S_1(b)\cap S_1(c)\cap U_m,\qquad
A'=S_1(b')\cap S_1(c')\cap W_{m+1}.
\]
The only neighbors of $b$ and $c$ in $W$ are their distinct partners
$b'$ and $c'$, respectively, so $b,c$ have no common neighbor in $W$.
Likewise, $b',c'$ have no common neighbor in $U$. Since $b,c\in U_{m-1}$,
any common neighbor of $b,c$ in $U$ is at distance at most $m$ from $o$.
Similarly, any common neighbor of $b',c'\in W_m$ in $W$ is at distance
at most $m+1$ from $o$. Thus the common neighbors of $b,c$ outside $A$
and those of $b',c'$ outside $A'$ lie in the induced subgraph
\[
G\!\left[Z\cup\bigcup_{i=0}^{m-1}(U_i\cup W_{i+1})\right].
\]
The automorphism given by the induction hypothesis sends $b$ to $b'$,
sends $c$ to $c'$, and fixes $Z$. It therefore gives a bijection
\[
\bigl(S_1(b)\cap S_1(c)\bigr)\setminus A
\longrightarrow
\bigl(S_1(b')\cap S_1(c')\bigr)\setminus A'.
\]
Consequently,
\[
|A'|-|A|=\tauedge(b',c')-\tauedge(b,c)\ge0,
\]
since $\tauedge(b,c)=t$ by \eqref{eq:inner-equalities} and
$\tauedge(b',c')\ge t$ by \eqref{eq:edge-defect}.

For $w\in A'$, applying \eqref{eq:pi-restriction} to both pairs
$b,b'$ and $c,c'$ gives $\pi(w)\in A$. The restriction in
\eqref{eq:pi-restriction} for $b,b'$ is injective, so $\pi|_{A'}:A'\to A$
is injective. As $|A'|\ge |A|$, it is also onto. In particular, the
common neighbor $u\in A$ has a preimage $w\in A'$, which is the unique
vertex determined by both $b$ and $c$ in \eqref{eq:pi-restriction}.

If $b,c$ are nonadjacent, their common upper neighbor $u$ gives a
common predecessor $d\in U_{m-2}$ by the preceding common predecessor
argument. Put $d'=\sigma(d)$. A good map from $B_1(d')$ to $B_1(b')$
is radial for $d_p$, since $h_p=0$ on $B_{m-1}(p)$ by induction.
Since $d'\in S_{m-1}(o)$, \eqref{eq:inner-equalities} and
Corollary~\ref{cor:unit-moves} give length one for each nonfixed move.
The map sends $c'$ to a common neighbor $z$ of $b',c'$ with $d_p(z)=m$.
This vertex belongs to
$Z_m\cup W_{m+1}$, as $b',c'$ have different unique neighbors in
$U$. If $z\in Z_m$, it is fixed by the automorphism from the induction
hypothesis and hence is a common neighbor of $b,c$. Then $z\ne u$ and
both vertices lie in $S_2(d)$,
contrary to Lemma~\ref{lem:local}\ref{local:cp} at $d$.
Thus $z\in W_{m+1}$. By \eqref{eq:pi-restriction}, $\pi(z)$ is a
common neighbor of $b,c$ in $S_2(d)$, so the same uniqueness gives
$\pi(z)=u$.

This proves that $\pi$ is bijective. Extend $\sigma$ by
$\sigma(u)=\pi^{-1}(u)$ on $U_m$. In particular,
\eqref{eq:pi-restriction} gives
\begin{equation}\label{eq:predecessor-correspondence}
b\sim u\quad\Longleftrightarrow\quad \sigma(b)\sim\sigma(u),
\qquad b\in U_{m-1},\ u\in U_m.
\end{equation}

\medskip
\noindent\emph{Propagation of equality.}
For $u\in U_m$ with partner $w=\sigma(u)$, all common neighbors
are in $Z$. At $w$, \eqref{eq:edge-defects} and $h_o(w)=0$ give
$0\le Dh_p(w)=t-n_Z(w)$, whereas
$\tauedge(u,w)\ge t$ by \eqref{eq:edge-defect}. Therefore
\begin{equation}\label{eq:new-inclusion}
h_p(w)=0,\qquad n_Z(w)=t,\qquad S_1(w)\cap Z\subseteq S_1(u)\cap Z.
\end{equation}
At $z\in Z_m$, the automorphism from the induction hypothesis matches
the neighbors of $z$ in $U_{m-1}$ with those in $W_m$. Their contributions
in \eqref{eq:edge-defects} cancel, leaving
\[
0\le Dh_p(z)=|S_1(z)\cap W_{m+1}|-|S_1(z)\cap U_m|\le0,
\]
where the last inequality follows from \eqref{eq:new-inclusion}.
Thus $h_p(z)=0$, and each new pair has the same neighbors in $Z_m$.
Since $S_m(p)=U_{m-1}\cup Z_m\cup W_{m+1}$ and $h_p=0$ on
$B_{m-1}(o)\cup B_{m-1}(p)$ by induction, we obtain $h_p=0$ on $B_m(p)$
for every $p\sim o$.

Starting with this improved radius at each neighbor and applying
the induction hypothesis along geodesics yields
\begin{equation}\label{eq:after-two}
h_b=0\quad\text{on }B_2(b)\qquad (b\in B_{m-1}(o)).
\end{equation}
Indeed for $d(o,b)=i\ge1$ the radius is $m+1-i$, and the
case $b=o$ follows from the hypothesis.

It remains to match the $Z_{m+1}$-neighbors of each new pair $u,w$.
Suppose $z\in Z_{m+1}\cap S_1(u)$ is nonadjacent to $w$. Choose
$v'\in S_m(p)\cap[p,z]$.
Since $d_o(v')\ge m$, we have $v'\in Z_m\cup W_{m+1}$.
Let $v=v'$ in the first case and $v=\pi(v')$ in the second.
Then $v\in S_m(o)$ is distinct from $u$ and adjacent to $z$,
using \eqref{eq:new-inclusion} in the second case.
Take a common predecessor $b$ of $u,v$ in $S_{m-1}(o)$.
We have $b\in U_{m-1}$ since $b\sim u$. Its partner
$b'=\sigma(b)$ is adjacent to $w$ by
\eqref{eq:predecessor-correspondence}. It is adjacent to $v'$ by the
same formula if $v'\in W_{m+1}$, and by the automorphism from the
induction hypothesis if $v'\in Z_m$.

The vertices $u,b'$ are both adjacent to $b$, and $d_p(u)-d_p(b')=2$
rules out an edge between them. Their common neighbor $w$ lies in
$S_2(b)$. Also, $d_o(z)-d_o(b)=2$ and the path $b-u-z$ has length two,
so $z\in S_2(b)$.
Since $w\notin B_1(z)$, \eqref{eq:after-two} and
Lemma~\ref{lem:distance-three} give $d(b',z)=3$, contrary to the
path $b'-v'-z$. This proves equality of the new partners'
$Z$-neighbor sets. Now \eqref{eq:edge-defects} gives $h_p(u)=0$
on $U_m$, which completes the equality on $B_m(o)\cup B_m(p)$.

Thus every matched pair $u,w$ has $t$ common neighbors in $Z$.
By Corollary~\ref{cor:unit-moves}, a good map from $B_1(u)$ to $B_1(w)$ moves each
nonfixed vertex along an edge, so it sends any paired neighbor $v\in U$ of $u$
to its sole $W$-neighbor $\sigma(v)$.
The inverse gives the converse. The pair exchange also preserves
the matching edges and adjacency to $Z$, so it is an automorphism.
\end{proof}

\begin{theorem}
Let $G$ be a connected locally finite simple graph with at least two
vertices, not assumed to be regular, whose Lin--Lu--Yau curvature is
bounded below by $K$. Assume that $h_x$ vanishes everywhere for every
vertex $x$. Then $G$ is $D$-regular for some integer $D>0$. Moreover,
$K\ge 2/D$ and $\kappa(y,z)=K$ for every edge $y\sim z$.
\end{theorem}

\begin{proof}
For an edge $y\sim z$, a direct calculation gives
\[
\Delta d_y(z)=1-\frac{2+\tau(y,z)}{\deg(z)}.
\]
Since $h_y(z)=0$, it follows that
\begin{equation}
    \label{eq:bounded-K}
    K=\frac{2+\tau(y,z)}{\deg(z)}.
\end{equation}
Exchanging $y$ and $z$ and using $h_z(y)=0$ gives the same expression
with $\deg(y)$ in the denominator. Thus $\deg(y)=\deg(z)$. By
connectedness, $G$ is $D$-regular for some $D>0$, and \eqref{eq:bounded-K} gives $K\ge 2/D$.

Finally, since $h_y(y)=h_y(z)=0$, Lemma~\ref{lem:laplacian-radiality}
applied with center $y$ gives $\kappa(y,z)=K$.
\end{proof}

\section{Bonnet--Myers sharp graphs}\label{sec:application}

\begin{proof}[Proof of Theorem~\ref{thm:main}]
Set $K=2/L$. For vertices $p,q$ at distance $L$, regularity gives
$\sum_v\Delta f(v)=0$, and the triangle inequality gives
$d_p+d_q\ge L$. Thus
\[
0\le\sum_v(h_p(v)+h_q(v))
=2|V|-K\sum_v(d_p(v)+d_q(v))
\le(2-KL)|V|=0.
\]
Consequently
\begin{equation}\label{eq:pole}
h_p=h_q=0,\qquad d_p+d_q=L\quad\text{on }V.
\end{equation}
This is actually an alternative proof of \cite[Theorems~5.4--5.5]{CKKLM2020}.

If $a\sim p$, then $d(a,q)=L-1$ by \eqref{eq:pole}.
Apply Theorem~\ref{thm:propagation} to the edge $pa$
with $p$ as the center and $m=L-1$.
It pairs $q\in W_L$ with $u\in U_{L-1}$, for which
$d(a,u)=d(p,u)+1=L$. Thus any neighbor of a pole is a pole, and
connectedness proves the claim.
\end{proof}

\begin{proof}[Proof of Corollary~\ref{cor:classification}]
Apply Theorem~\ref{thm:main} and the classification
\cite[Theorem~1.6]{CKKLM2020}. 
\end{proof}

\section*{Acknowledgments}
This work is supported by the Scientific Research Innovation Capability Support Project for Young Faculty (Grant No. SRICSPYF-ZY2025160) and the National Natural Science Foundation of China (Grant No. 12431004).

\printbibliography
\end{document}